\documentclass[reqno]{amsart}
\usepackage{amsmath}%
\usepackage{amsthm}
\usepackage{amsfonts}%
\usepackage{amssymb}%
\usepackage[abbrev, nobysame]{amsrefs}
\usepackage[foot]{amsaddr}
\usepackage{enumitem}
\usepackage{graphicx}
\usepackage{fullpage}
\usepackage{color}
\usepackage[utf8]{inputenc}
\usepackage[english]{babel}
\usepackage{soul}
\usepackage{cancel}

\usepackage{mathtools}
\usepackage{esint}

\newcommand{\ep}{\varepsilon}

\newcommand{\Om}{\Omega}

\newcommand{\R}{\mathbb R}

\newcommand{\Vol}{\mathrm{Vol}}

\newtheorem{theorem}{Theorem}[section]

\newtheorem{condition}{Condition}

\newtheorem{lemma}[theorem]{Lemma}

\newtheorem{proposition}[theorem]{Proposition}
\newtheorem*{remark}{Remark}

\begin{document}
\date{\today}
\begin{abstract}
    Given a solution of $-\Delta u =u$ on a set $\Omega \subset \mathbb R^3$ and which can be analytically extended to a larger set $\Omega'$, we construct finite sums of Bessel functions of the first kind and rescaled toral eigenfunctions that approximate $u$ uniformly on $\Omega$. The number of terms needed for a given error term is bounded in terms of the radius of $\Omega'$, the distance between $\partial\Omega$ and $\partial\Omega'$ and the number of Harnack balls needed to go from $\partial\Omega'$ to $B_{10R}$ while avoiding $\Omega$.
\end{abstract}
	\title{Extension properties of solutions to the Helmholtz equation in $\mathbb R^3$ and approximation by rescaled toral eigenfunctions}
	\author{Philippe Charron}
    \address{Department of Mathematics, University College London, Gower Street, London, WC1E 6BT, UK}
\email{p.charron@ucl.ac.uk}
	\maketitle

\section{Introduction}

\subsection{Extension properties of solutions to Helmholtz equation: motivation}\hfill

\medskip

Given a set $U \subset B_R \subset  \mathbb R^d$ and a function $u$ which solves\footnote{By rescaling, this question also encompasses solutions to $-\Delta u = \lambda^2u$.} $-\Delta u = u $, how fast can one approximate $u$ using functions $u'$ which solve $\Delta u' = u'$ on a larger set? Also, how fast can $u$ be approximated by rescaled toral Laplacian eigenfunctions?

\medskip

An answer to these questions can lead to many constructive results in the study of nodal sets of Laplacian eigenfunctions. Let's say one wants to construct eigenfunctions of the Laplace-Beltrami operator on $\mathbb T^3$ with a nodal set of a given topology. First, consider a domain $\Omega$ with analytic boundary $\Gamma$ and such that $\Gamma$ has the desired topology. We know from the results of \cite{morrey1957analyticity} that we can analytically extend  the first Dirichlet Laplacian eigenfunction $\phi_1(\Omega)$ to a larger set $\Omega'$. By Hopf's lemma, if we can approximate $\phi_1$ close enough on $\Omega'$ by another solution $\phi_1'$, then by elliptic estimates we can show that the zero set of $\phi_1'$ is homotopic to the zero set of $\phi_1$. Hence, if we know the set $\Omega'$ of the analytic extension of $\phi_1$, then knowing the rate of approximation of the function $\phi_1$ by rescaled toral eigenfunctions on $\Omega'$ gives us an explicit way of constructing eigenfunctions with a given topology and eigenvalue bounded from above.

\medskip

Several results have been proved on the extension properties of solutions to elliptic equations (see \cite{BAGBY199669}, \cite{enciso2021approximation}, \cite{ruland2019quantitative}), but where the dependence of the error terms on the domains $\Omega$ and $\Omega'$ is not explicit.

\medskip

Obviously, the approximation of $u$ on a set $\Omega$ will depend on the geometric properties of $\Omega$ and the extension domain $\Omega'$. We will make the our estimates depend on the diameter $2R$ of $\Omega$, the distance $t$ between $\partial \Omega'$ and $\partial\Omega$  and the number $K$ of Harnack balls needed to move from $\partial \Omega'$ to $B_{10R}^c$ while staying away from $\Omega$. More precisely, we will work in the following setting:

\medskip

 \begin{condition}\label{con:firstomega}
        We consider open sets $\Omega \subset B_R$ for some fixed $R$. We assume that $\Omega$ and $\Omega^c$ are connected. 
    \end{condition}
    
  \begin{condition}\label{con:secondomega}
      For any $t/3 < t' <t$ and any $x \in \Omega_{t} \backslash \Omega_{t'}$, there is a sequence of $K$ points $x_i$ such that $x_1=x$, $d(x_i,\Omega)>t/10$, $d(x_i, x_{i+1})<t/100$ and $|x_K| \geq 10R$.  In particular, this implies that $\Omega_{t'}$ and $\Omega_{t'}^c$ are connected.
  \end{condition}
  \begin{remark}
        One can see $K$ as an analogue of the distance from $x$ to $\partial B_{10R}$ with the hyperbolic-type metric $\tilde{g}(x) :=dist(x,\partial \Omega)^{-2}g_0 $, where $g_0$ is the standard flat metric. Also, the choice of $10R$ is arbitrary, one could replace it with any $CR$ with $C >1$. The factor $10$ was chosen for convenience.
  \end{remark}

    \begin{condition}\label{con:firstu}
         We consider functions $u$  which solve $-\Delta u = u$ on $\Omega_t$ and such that $\sup_{\Omega_t} |u| \leq M$.
    \end{condition}

\subsection{Main results}\hfill

\medskip

The first main result of this paper concerns the global approximation of $u$ using finitely many Bessel functions of the first kind:

\begin{theorem}\label{thm:maintheorem1}
    Let $\Omega$ and $u$ obey conditions \ref{con:firstomega}, \ref{con:secondomega} and \ref{con:firstu}. Assume that $t < t_0$. There is a constant $C$ independant on $R$, $t$, $K$ and $M$ such that for any $\epsilon>0$,  there is a function $u_{\epsilon}: \mathbb R^3 \to \mathbb R$ such that 

    \begin{align}
        u_\epsilon(x) &:=  \sum_{\substack{m \leq C^K \log\frac{R M}{t \epsilon} \\ |j| \leq m}}a_{m,j}J_m^j(x)\, ,\\
        \sup_\Omega |u-u_\epsilon| &\leq \epsilon\, .
    \end{align}
\end{theorem}

\begin{remark}
    If we define $\omega$ as the collection of sets $\Omega$ with obey conditions \ref{con:firstomega} and \ref{con:secondomega}, $H_{\Omega}$ as the set of solutions to $-\Delta u =u$ on $\Omega_t$ such that $\sup_{\Omega_t}|u| \leq 1$ and $B_a$ as the set of linear combinations of $J_n^l$ such that $n \leq a$, then by Theorem \ref{thm:maintheorem1}, we have that $$\sup_{\Omega \in \omega}\sup_{u \in H_{\Omega}}\inf_{f \in B_a}\|u-f\|_{L^\infty(\Omega)} < C_1e^{-C_2a}$$ for some $C_1, C_2$ depending on $R$, $t$ and $K$. This is quite similar Theorem 2.4 in \cite{enciso2021approximation},  the approximation properties of harmonic functions by harmonic polynomials in \cite{Andrievskii1993UniformHA} or the approximation of analytic functions by polynomials in \cite{MR143946}, except that our result allows for an explicit control of $C_1$ and $C_2$. 
\end{remark}

\medskip

Our second main result concerns the approximation of $u$ in $\Omega$ using rescaled toral eigenfunctions. Some results on the approximation of solutions to Helmholtz equation by plane waves can be found in \cite{ChenChengLi+2026}, \cite{Moiola2011}, and approximation by toral eigenfunctions in \cite{enciso2023localization}. Our next result gives a quantitative improvement of theorem 1.2 in \cite{enciso2023localization}:  Let $\mathbb T^3 := \mathbb R^3 / (2 \pi \mathbb Z^3)$ and $-\Delta_g$ be the (positive) Laplace-Beltrami operator on $\mathbb T^3$. Let $\psi: \mathbb R^3 \to \mathbb T^3$ be the canonical projection. We have the following result:

\begin{theorem}\label{thm:maintheorem2}
    Let $\Omega$ and $u$ obey conditions \ref{con:firstomega}, \ref{con:secondomega} and \ref{con:firstu}. There is a constant $C$ independant of $\Omega$ and $u$ such that for any $\epsilon >0$, there is a solution $\phi_\lambda$ of $-\Delta_g \phi_\lambda = \lambda^2 \phi_\lambda$ such that 

    \begin{align}
        \sup_{x \in \frac{\Omega}{\sqrt{\lambda}}} \left| u(\sqrt{x\lambda}  ) -  \phi_\lambda(\psi(x))\right| < \epsilon\, ,\\
        \lambda \leq \left( \frac{ MR}{\epsilon t} \right)^{C^K\log\log \frac{ MR}{\epsilon t}} \,.\label{eq:boundsonlambda}
    \end{align}
\end{theorem}
\begin{remark}
    The constants in Theorems \ref{thm:maintheorem1} and \ref{thm:maintheorem2} could be computed directly, but for the sake of simplicity we will not do it here. We also note that by rescaling, our results also hold for solutions of $-\Delta u = \lambda^2 u$.

    Furthermore, it is very likely that Theorems \ref{thm:maintheorem1} and \ref{thm:maintheorem2} remain true in any dimension $d \geq 3$, but with constants depending on $d$. There is an addition formula for Bessel functions which is valid for any dimension $d \geq 3$ in \cite{HiromochiITOH202518-251219}. The rest of the proof could be adapted to arbitrary dimensions. We simply chose to not pursue this here.
\end{remark}

 \subsection{Proof strategy}\hfill

 \medskip
 
Our scheme to approximate $u$ will go as follows:

\begin{itemize}
    \item[Step 1:] We will find a suitable set $\Omega'$ such that $\Omega_{t/3} \subset \Omega' \subset \Omega_{2t/3}$ and $\Omega'$ has bounded sectional curvatures. Then, we will use the Green's function boundary expansion of $u$ and approximate it as a function $u_{\epsilon,1}$ using a finite number of poles.
    \item[Step 2:] We will use a pole-pushing argument (similar to the one from \cite{Runge1885}, \cite{Walsh1929}  and \cite{Andrievskii1993UniformHA}) to approximate the function $u_{\epsilon,1}$ by a function $u_{\epsilon,2}$ which only has poles outside of $B_{10R}$.
    \item[Step 3:] We will approximate $u_{\epsilon,2}$ with a finite sum $u_{\epsilon,3}$ of Bessel functions of the first kind .
    \item[Step 4:]We will approximate $u_{\epsilon,3}$ by a finite sum of complex exponentials $u_{\epsilon,4}$ with rational frequencies with fixed denominators, and rescale it to a toral eigenfunction.
\end{itemize}

\subsection{Acknowledgments} \hfill

\medskip

The author would like to thank Dan Mangoubi and Iosif Polterovich for positive encouragement over the course of the research and writing of this paper, as well as Misha Sodin and Sasha Logunov for helpful suggestions.

\subsection{AI disclosure} \hfill

\medskip

The author declares that no AI tool was used at any point during the process of making this paper. It was done entirely the old-fashioned way.

\section{Notation and estimates on Bessel functions}
\subsection{Notation}\hfill

\medskip

Throughout the paper, the constants $C$ may change from line to line, but will always be independent on the other parameters.

We denote by $j_n$ and $\gamma_n$ the spherical Bessel functions of the first and second kind, see \cite{abramowitz1964handbook} or \cite{watson1944treatise}.

We also denote the spherical harmonics $H_n^l$ as

\begin{align}
    H_n^l(\theta,\phi) = C_n e^{il\theta}P_m^l(\cos \phi)\, ,
\end{align}

where the $C_n$ are chosen such that $H_n^l$ are $L^2$-normalized on the unit sphere. We will use the convention that $H_n^l \equiv 0$ if $|l| >n$.

We will now introduce the following notation in polar coordinates:

\begin{align}
J_n^l(x) := j_n(r) H_n^l(\theta,\phi)\, ,\nonumber\\
    Y_n^l(x) := y_n(r) H_n^l(\theta, \phi) \nonumber\, .
\end{align}

\subsection{Facts about asymptotics of Bessel functions}\hfill

\medskip

The following estimates can be found in \cite{watson1944treatise}:
\begin{itemize}
    \item For any $x \in \mathbb R^3$, we have

\begin{align}
    |J_n^l(x)| \leq \frac{C}{ n! } \left(\frac{|x|}{2}\right)^{n}\label{eq:boundsonbesselfirstkind}\, .
\end{align}
\item 
If $|x|>t$ and $t<t_0$, then
\begin{align}
    |Y_n^l(x)| \leq C(t_0) n! \left(\frac{2}{t}\right)^{n+1}\label{eq:boundsonbesselsecondkind}\, .
\end{align}
\item If $|x|>R$ and $n \leq CR$,
\begin{align}
    |Y_n^l(x)| \leq Cn! \, .\label{eq:boundsonyn1}
\end{align}
\item If $|x|>R$ and $n > CR$,

\begin{align}
    |Y_n^l(x)| \leq Cn!\left( \frac{2}{R} \right)^{n+1} \label{eq:boundsonyn2}\, .
\end{align}
\end{itemize}

We will also use the Funk-Hecke formula: if $y$ is such that $|y|=1$, then

\begin{align}
    e^{iy\cdot x} = \sum_{\substack{m\geq 0\\ |j|\leq m}} 4\pi i^m J_m^j(x) \overline{H_m^j(y)}\, .\nonumber
\end{align}

Since the $H_n^l$ are orthonormal, by multiplying with $H_m^j(y)$ and integrating over the sphere, we obtain that

\begin{align}
    \int_{S^2} H_n^l(y) e^{iy\cdot x}dy = 4 \pi i^n J_n^l(x)\, .\label{eq:fouriertransformbessel}
\end{align}

\subsection{Addition formulas for Bessel functions}\hfill

\medskip

One of the main tools used in the paper is the following expansion for Bessel functions:

\begin{theorem}[\cite{Friedman1954Addition}, \cite{Felderhof1987}]\label{thm:additiondim3}
    If $|x|>|t|$, then we have the following formula:

\begin{align}
    Y_n^l(x-t) = \sum_{\substack{m \geq 0 \\ |j| \leq m}} A(n,l,m,j,t) Y_{m}^{j}(x) \label{eq:additionstheoremsecondkind}\, ,\\
    A(n,l,m,j,t)  := \sum_{\substack{o \geq 0 \\ |k| \leq o}} J_o^k (t) i^{n+m-o} \int_{S^2} H_n^l H_m^j H_o^k \, .\label{eq:defa}
\end{align}

If $|t|>|x|$, we have the following formula:
\begin{align}
       Y_n^l(x-t) = \sum_{m,j}B(n,l,m,j,t)J_n^l (x) \label{eq:additionsecondfirst}\, ,\\
    B(n,l,m,j,t)| = \sum_{\substack{o \geq 0 \\ |k| \leq o}} 4\pi i^{n-m + o} Y_o^k(t) \int_{S^2} H_n^l H_m^j H_o^k \, .\label{eq:bnlmjtdef}
\end{align}
 \end{theorem}

\begin{remark}
    One can see how formula \eqref{eq:additionstheoremsecondkind} can be used to "move" poles. The expansion \eqref{eq:additionstheoremsecondkind} diverges if $|x|<|t|$, but truncating the expansion gives a function which only has a pole of finite order at $x=0$. 
\end{remark}
We will find estimates for $A(n,l,m,j,t)$ and $B(n,l,m,j,t)$:

\begin{lemma}\label{lemma:boundsonaandb}
    For any $n,l,m,j$ and $t<t_0$, 

    \begin{align}
        |A(n,l,m,j,t)| &\leq \frac{C(|t|/2)^{\sup (|m-n|, |l-j|)}}{(\sup (|m-n|, |l-j|)!}\, .\label{eq:boundsona}
        \end{align}
    Also, if $|t|>10R$ then
\begin{align}
        |B(n,l,m,j,t)| &\leq C (m+n+1)! \qquad & \text{if} \quad \sup(|m-n|,|l-j|) \leq CR\, ,\label{eq:boundsonbn1}\\
        |B(n,l,m,j,t)| &\leq C (m+n+1)!(1/5R)^{m+n+1} \qquad & \text{if} \quad \sup(|m-n|,|l-j|) > CR \, .\label{eq:boundsonbn2}
    \end{align}
\end{lemma}

\begin{proof}
    
First,  $\int_{S^2} H_n^l H_m^j H_o^k = 0$ if either
\begin{enumerate}
    \item $k \neq l-j$,
    \item $n-l+o$ is odd,
    \item $o< |n-m|$, $o > n+m$ or $o < |l-j|$.
\end{enumerate}

Since the $H_n^l$ are orthonormal, by Cauchy-Schwartz, $|\int_{S^2} H_n^l H_m^j H_o^k| \leq 1$.

We also note that $ J_0^0(t) = 1- c|t|^2 + o(|t|^2)$ as $t \to 0$. Therefore, there exists $t_0$ such that if $|t| \leq t_0$, then $J_0^0 (t) \in (1 - C|t|^2, 1+C|t|^2)$.

This implies that if $(m,j) = (n,l)$ and $t<t_0$, then $A(n,l,m,j,t) = J_0^0(|t|)+ O(|t|^2)$.
Using the bounds \eqref{eq:boundsonbesselfirstkind} for Bessel functions of the first kind, we obtain the following inequality

\begin{align}
    |A(n,l,m,j,t)|  &\leq  \sum_{\substack{o \geq 0 \\ |k| \leq o}} |J_o^k (t) \int_{S^2} H_n^l H_m^j H_o^k|\,\nonumber \\
    &\leq \sum_{\substack{o \geq 0 }} |J_o^{l-j}(t) \int_{S^2} H_n^l H_m^j H_o^{l-j}| \,  \nonumber\\ 
    &\leq \sum_{\substack{o = \sup( |m-n|,|l-j| }}^{m+n}  (|t|/2)^o/o!\, \nonumber\\
    &\leq \frac{C(|t|/2)^{\sup (|m-n|, |l-j|)}}{\sup (|m-n|, |l-j|)!}\, .
\end{align}

Similarly, using the bounds \eqref{eq:boundsonbesselsecondkind}, we obtain that 

\begin{align}
    |B(n,l,m,j,t)|\leq  4\pi \sum_{\substack{o = \sup( |m-n|,|l-j| )}}^{m+n} |Y_o^{l-j}(t)| \, .
\end{align}

Now, if $|t| >10R$ and $\sup(|m-n|,|l-j|) \leq CR$, 

\begin{align}
    \sum_{\substack{o = \sup( |m-n|,|l-j| )}}^{m+n} |Y_o^{l-j}(t)| &\leq \sum_{\substack{o = \sup( |m-n|,|l-j| )}}^{m+n} Co! \, ,\nonumber\\
    &\leq C(m+n+1)! \, .
\end{align}

Finally, if $|t| >10R$ and $\sup(|m-n|,|l-j|) > CR$, then

\begin{align}
    \sum_{\substack{o = \sup( |m-n|,|l-j| )}}^{m+n} |Y_o^{l-j}(t)| &\leq  \sum_{\substack{o = \sup( |m-n|,|l-j| )}}^{m+n}C (o+1)!\left(\frac{2}{10R}\right)^{o+1} \, ,\nonumber\\
    &\leq C (m+n+1)! (1/5R)^{m+n+1} \, .
\end{align}

This completes the proof of Lemma \ref{lemma:boundsonaandb}.
\end{proof}

\section{Step 1: approximation of $u$ using the free Green's kernel}

We start by approximating $u$ with a finite sum of Bessel functions of the second kind at well-localized poles:

\begin{proposition}\label{prop:firstapproximation}
    Let $\Omega$ and $u$ obey conditions \ref{con:firstomega}-\ref{con:firstu}.
    
Then, for any $\epsilon > 0$, there exists a domain $\Omega' \subset (\Omega_t \backslash \Omega_{t/3})$, a set $\{y_j, j \leq N_p(\epsilon)\} \subset \partial \Omega'$ and a solution $u_{\epsilon,1}$ to $-\Delta u_{\epsilon,1}  = u_{\epsilon,1}$ with the following properties:

\begin{align}
    u_{\epsilon,1}(x) &= \sum_{j \leq N_p(\ep)} \sum_{\substack{a \leq 1 \\ |b| \leq a}} a_a^b(j) Y_a^b(x-y_j)\, ,\label{eq:expansionuepsilon3}\\
    \sup_\Omega |u - u_{\epsilon,1}| &\leq \frac{\epsilon}{4}\label{eq:boundsuepsilon1} \, ,\\
    |N_p(\ep)| &\leq  C \ep^{-2} |\partial \Omega'|^3   M^2 t^{-6}\, ,\\
    |a_a^b(j)| &\leq C    \ep^2|\partial \Omega'|^{-2}M^{-1}t^5 \, .
\end{align}

\end{proposition}

Let $G(x,y)$ be the real part of the free Green's function for the Helmholtz equation in $\mathbb R^3$:

\begin{align}
    G(x,y) := Re\left(\frac{e^{i|x-y|}}{|x-y|}\right) = \frac{\cos(|x-y|)}{|x-y|}\nonumber\, .
\end{align}

We know that for any bounded connected open set $\Omega''$ with $C^1$ boundary and function $u$ that satisfies $-\Delta u = u$, 

\begin{align}
    u = \int_{\partial \Omega''} \left( u(y) \nabla_y G(x,y) + G(x,y)\nabla u(y)\right)\cdot \nu(y) dy\label{eq:expansiongreenfunction}\, .
\end{align}

Therefore, proving Proposition \ref{prop:firstapproximation} amounts to finding an expansion such as \eqref{eq:expansiongreenfunction} on a  set $\Omega' \supset \Omega$ and approximating it with a Riemann sum.

We have the freedom to choose any set $\Omega'$ such that $\Omega \subset \Omega' \subset \Omega_t$. We will start the proof of Proposition \ref{prop:firstapproximation} by choosing such a set with prescribed bounds on principal curvatures, as that will allow us to bound the error term in the Riemann sum approximation more easily:

\begin{lemma}\label{lemmaomegaprime}
    Let $\Omega \subset \R^3$ be an open set which obeys conditions \ref{con:firstomega} and \ref{con:secondomega}. Then, there exists a set $\Omega'$ such that $\Omega_{t/3} \subset \Omega' \subset \Omega_{2t/3}$ and the principal curvatures of $\partial \Omega'$ are bounded by $C/t$. Furthermore, we have the following upper bound for its surface area:

    \begin{align}
        |\partial \Omega'| \leq CR^3 t^{-1}\, .
    \end{align}
\end{lemma}

\begin{proof}

By the triangle inequality, the distance between any point of $\partial \Omega_{t/2}$ and either $\partial \Omega_{t/3}$ or $\partial \Omega_{2t/3}$ is at least $t/100$.

Consider a tiling $T_t$ of $\mathbb{R}^3$ with cubes of sidelength $t/10000$. Shift $T_D$ such that $\partial \Om_{t/2}$ does not intersect the corner of any cube. Consider the set $Q$ of cubes in $T_t$ that intersect $\partial \Om_{t/2}$. Let $F$ be the set of all faces of cubes in $Q$ that are facing inwards (that are path-connected to the origin on the complement of $Q$.

We now subdivide the set $Q$ into of smaller cubes of size $t/30000$. Let $Q'$ be the set of such cubes $q'$ such that $\partial q' \cap \overline{F} \neq \emptyset$. We remark that the total number of cubes in $Q'$ is less or equal than $C R^3 / t^3$

Each cube in $Q'$ has either $3$ neighbours (a 3D corner) or $4$ neighbours (a 2D corner or a flat surface). Every 3D corner is adjacent via faces with $3$ 2D corners. Every 2D corner is connected to $2$ 2D corners and $2$ flat parts, or one 2D corner, $2$ flat parts and $1$ 3D corner. This is true since 3D corners are never congruent by our construction. 

Let $A$ be the set of the centers of the cubes in $q'$. We create the surface $\partial\Omega'$ in the following way:

\begin{enumerate}
    \item Connect any two centers by a segment if their cubes in $q'$ touch by a full side.
    \item Glue a face to each set of $4$ segments that create a loop (or a 2D square in $\R^3$).
        \item If three faces form an octant, replace them with an eight of a sphere.
    \item If two remaining faces form a right angle, replace them with a $1/4$-cylinder.

\end{enumerate}

The surface $\partial\Omega'$ is formed of flat parts, quarter-cylinders of radius $t/30000$ and quarter-spheres of radius $t/30000$. Only one of the connected components of $\mathbb R^3 \backslash \partial\Omega'$ is bounded, and we choose it for $\Omega'$.

By construction, $\partial\Omega'$ is $C^1$ and each of the pieces that form it have principal curvatures bounded by $C/t$. There are at most $CR^3 / t^3$ such pieces and each of them has area bounded by $C t^2$. Therefore, $|\partial \Omega'| \leq CR^3 t^{-1}$, which completes the proof of Lemma \ref{lemmaomegaprime}.

\end{proof}

We now want to approximate the integral \eqref{eq:expansiongreenfunction} using a finite sum.

\begin{lemma}\label{riemannsumharmonicfunctionrunge}
    Let $\Omega \subset \Omega' \subset \Omega"$ be three simply-connected open sets  and $u: \Omega" \to \R$ be such that
    \begin{enumerate}
        \item $dist(\partial \Om, \partial \Om') > t/3$ and $dist(\partial \Om', \partial \Om") > t/3$
        \item $\partial \Omega'$ is $C^1$ and the sectional curvatures of $\partial \Omega'$ are bounded from above by $Ct^{-1}$ for some fixed constant $C$.
        \item $u$ solves $-\Delta u =u$ and $\sup_{\Omega"} |u| \leq M$.
    \end{enumerate} 

Then, for any $\epsilon > 0$, there exists a set $\{y_j, j \leq N_p(\epsilon)\} \subset \partial \Omega'$ and a solution $u_{\epsilon,0}$ to $-\Delta u_{\epsilon,0}  = u_{\epsilon,0}$ with the following properties:

\begin{align}
    u_{\epsilon,0}(x) &= \sum_{j \leq N_\ep} a_j G(x,y_j) + b_j \partial_{\nu(y_j)} G(x,y_j)\, ,\label{eq:expansionuepsilon}\\
    \sup_\Omega |u - u_{\epsilon,0}| &\leq \frac{\epsilon}{4}\, ,\\
    |N_p(\ep)| &\leq  C \ep^{-2} |\partial \Omega'|^3   M^2 t^{-6}\, ,\\
    |a_j|+ |b_j| &\leq C    \ep^2|\partial \Omega'|^{-2}M^{-1}t^5\, .
\end{align}
\end{lemma}

\begin{proof}

Since $u$ solves $-\Delta u = u$, we have the following elliptic estimates (see \cite{gilbarg2001elliptic}): if $|\alpha| \leq 2$ and $\sup_{\Omega"}|u| = M$,

\begin{align}
    \sup_{\partial \Omega'} |\partial^a u| \leq C M t^{-|\alpha|}\, .\label{eq:boundsonnablau}
\end{align}

Also, for any $i,j=1,2,3$, $x \in \Omega$ and $y \in \partial \Omega'$, we have the following estimates on $G$:

\begin{align}
    |G(x,y)| \leq Ct^{-1}\, ,\\
    |\partial_{y_i}G(x,y) | \leq Ct^{-2} \, ,\\
    |\partial_{y_i y_j} G(x,y)| \leq Ct^{-3} \, .
\end{align}

Let $\{y_j, j \leq N_r\} \subset \partial \Omega'$ be a collection of points such that $\forall y \in \partial \Omega'$,  $\inf_{j \leq N_r} |y-y_j|<r $. Assume that $r < t/C$ for a large constant $C$. 

For $j \leq N_r$, let $V_{j} \subset \partial \Omega'$ be the Voronoi cell associated to $y_j$, i.e. the set of points which are closed to $y_j$ than any other $y_{j'}$. For any $y \in \partial \Omega'$, we say that $v(y) = y_j$ if $y \in V_{j}$. This implies that $v$ is defined on $\partial \Omega'$ except for a measure $0$ set of points.

Let $U_r$ be the Riemann sum of \eqref{eq:expansiongreenfunction} associated to this Voronoi partition:

\begin{align}
   U_r(x) &:= \sum_{j \leq N_r} \Vol(V_j) \left( G(x,y_j) \nabla_j u(y_j)\cdot \nu(y_j) - u(y_j) \nabla_yG(x,y_j)\cdot \nu(y_j) \right) \, ,\\
   &:= \sum_{j \leq N_r} a_{j}G(x,y_j) + b_{j}\partial_\nu G(x,y_j) \, ,
\end{align}
where $a_{j}:= \Vol(V_{j})\nabla_y u(y_j)\cdot \nu(y_j) $ and $b_{j} := -\Vol(V_{j})u(y_j)$.

By using the bounds \eqref{eq:boundsonnablau} on $\nabla u$, we obtain that

\begin{align}
    |a_{j}| &\leq C |V_{j}|M/t \label{boundsonab1}\, ,\\
    |b_{j}| &\leq |V_{j}| M\label{boundsonab2}\, .
\end{align}

We have the following bounds for the error term:

\begin{align}
    |u(x)- U_r(x)| &\leq   \int_{\partial \Omega'} \left| G(x,y') \nabla_y u(y')\cdot \nu(y') -G(x,v(y')) \nabla_y u(v(y'))\cdot \nu(v(y')) \right|  dy' \nonumber \\ &+  \int_{\partial \Omega'}\left| u(y') \nabla_y G(x,y') \cdot \nu(y') - u(v(y')) \nabla_y G(v(y'))\cdot \nu(v(y'))  \right| dy'\, .
\end{align}

By noting the fact that the principal curvatures of $\partial \Omega'$ are bounded by $Ct^{-1}$, this implies that the norm of the surface gradient of $\nu$ is bounded by $Ct^{-1}$, a simple computation gives us the following estimate:

\begin{align}
    \sup_{\Omega} |u- U_r| \leq C|\partial \Omega'|  M r t^{-3} \label{eq:errorestimateur}\, .
\end{align}

We now set $r(\epsilon) := \ep C|\partial \Omega'|^{-1}  M^{-1} t^{3}/4$, and we choose a set of points $\{y_j\}, j \leq N_p(\epsilon)$ such that $\forall y \in \partial \Omega'$,  $\inf_{j \leq N_r} |y-y_j| < r(\ep)$. It is straightforward to see that we can choose the $y_j$ such that $N_p(\epsilon) \leq C |\partial \Omega'| r(\ep)^{-2}$, which implies that

\begin{align}
    N_p(\epsilon)\leq C \ep^{-2} |\partial \Omega'|^3   M^2 t^{-6}\, .
\end{align}

We now fix $u_{\epsilon,0} := U_{r(\epsilon)}$. Using inequality \eqref{eq:errorestimateur}, we deduce that 
\begin{align}
    \sup_\Omega |u-u_{\ep,0}| < \ep/4 \, .
\end{align}

Since $r(\ep)$ is much smaller than $t$, 

\begin{align}
    |V_j| \leq Cr(\epsilon)^2 \leq C\ep^2 |\partial \Omega'|^{-2}  M^{-2} R^{6}\label{eq:boundsonvj}\, .
\end{align}

Furthermore, by inserting the estimate \eqref{eq:boundsonvj} into \eqref{boundsonab1} and \eqref{boundsonab2} we obtain the following bound :

\begin{align}\label{boundsonA}
|a_j|+|b_j|  \leq C t^5 M^{-1}  \ep^2|\partial \Omega'|^{-2} \, .
\end{align}

This completes the proof of Lemma \ref{riemannsumharmonicfunctionrunge}

\end{proof}
We are now ready to complete the proof of Proposition \ref{prop:firstapproximation}.

\begin{proof}[Proof of Proposition \ref{prop:firstapproximation}]

We start by  noting that $G(x,y) = Y_0^0(x-y)$. By using the addition formula \eqref{eq:additionstheoremsecondkind}, for any $\nu \in \mathbb S^2$ we get the following expansion:

\begin{align}
    \partial_{\nu(y)} G(x,y) = \sum_{|j| \leq 1} a_j(\nu) Y_1^j(x-y)\, ,
\end{align}
where $|a_j(\nu)|$ are uniformly bounded by some constant $C$ independant of $\nu$.

By using Lemmas \ref{lemmaomegaprime} and \ref{riemannsumharmonicfunctionrunge}, we can define the following expansion:
\begin{align}
   u_{\epsilon,1}(x) &:= \sum_{j \leq N_p(\epsilon)} \sum_{\substack{a \leq 1\\ |b| \leq a}} \alpha_a^b(j) Y_n^l (x-y_j)\, ,\\
   \sup_\Omega |u-u_{\ep,1}| &\leq \ep/4 \, ,
\end{align}

with the bounds  $ |\alpha_a^b(j)|< Ct^5 M^{-1} \epsilon^2 |\partial \Omega'|^{-2}$ and $N_p(\epsilon) \leq C\ep^{-2} |\partial \Omega'|^3 M^2t^{-6}$.

This completes the proof of Proposition \ref{prop:firstapproximation}.

\end{proof}

\section{Step 2: Pushing the poles of $u_{\ep,1}$ outside of $B_{10R}$}

With $A(n,l,m,j,t)$ already defined as \eqref{eq:defa}, we define the following:

\begin{align}
A^1(n,l,m,j,t) &:= A(n,l,m,j,t)\nonumber\\
A^2(n,l,m,j,  \{t_1,t_2\}, \{N_1\}) &: = \sum_{\substack{m \leq N_{1}\\ |j| \leq m}} A(n,l,m,j, t_2)  A^{k}(m,j,a,b, t_1)\nonumber\\
    A^{k+1}(n,l,a,b, \{t_i\}, \{N_i\})&:= \sum_{\substack{m \leq N_{k}\\ |j| \leq m}} A(n,l,m,j, t_k)  A^{k}(m,j,a,b, \{t_i\}, \{N_i\}) \quad \text{for} \quad  k \geq 2\nonumber
\end{align}

The following result will allow us to move the poles of $u_{\ep,1}$ outside of $B_{10R}$ with a controlled error in $\Omega$:
\begin{proposition}
    
\label{lemma:approxwithpolesmoved}
    Let $u_{\epsilon,1}$ be defined as in \eqref{eq:expansionuepsilon}. For any $j \leq N_p(\epsilon)$, let $y_{i,j}, i \leq K$ be a sequence of points defined by condition \ref{con:secondomega}. Then, by choosing $t_{ij} := y_{i+1,j}-y_{ij}$ and $N_j' :=C^j\log \frac{M|\partial \Omega'|}{\ep t} $ we have the following expansion:    
\begin{align}
    u_{\epsilon,2}(x) :=& \sum_{j \leq N_p(\epsilon)} \sum_{\substack{n \leq N_K'\\ |l| \leq n}} \sum_{\substack{a \leq 1\\ |b| \leq a}} A^K(n,l,a,b, \{t_{ij}\},\{N_{j}'\}) \alpha_a^b(j) Y_n^l(x-y_{K,j}) \label{eq:expansionuepsilonsecondkind2}\, ,\\
    |A^K(n,l,a,b, \{t_i\}, \{N_i\})| &\leq \frac{3^{N_1 + N_2 \ldots N_{K-1}} \left(\frac{t}{200}\right)^{\sup(|n-1|,|l-1|)!}}{\sup(|n-1|,|l-1|)!}\\
    \sup_\Omega |u_{\epsilon,1}-u_{\epsilon,2}| <& \,  \epsilon/4 \label{eq:boundsepsilon2} \, .
\end{align}

\end{proposition}
Our first step in proving Proposition \ref{lemma:approxwithpolesmoved} is to understand how the coefficients $A^k$ grow:

\begin{lemma}\label{lemma:boundsonak}
    There are constants $t_0$, $N_0$ and $C_0$ such that if $a=0,1$, $|b|\leq a$, $|t_i|<t<t_0$, $N_1 > N_0$ and $N_k \geq C_0 N_{k-1}$, then for any $k\geq 2$
    \begin{align}
        |A^k(n,l,a,b, \{t_i\}, \{ N_i\} )| \leq \frac{3^{N_1 + N_2 \ldots N_{k-1}} (t/2)^{\sup(|n-1|,|l-1|)!}}{\sup(|n-1|,|l-1|)!}\label{eq:boundsonAk} \, .
    \end{align}
\end{lemma}

\begin{proof}

 To simplify the argument, we will only give the proof for the case $a=b=0$. The cases $a=1$, $b=-1,0,1$ are done in exactly the same manner.

    For $k=2$, We have that if $ n \geq |l| \geq N_1$ then

\begin{align}
    |A^2(n,l,0,0, \{t_1, t_2\}, N_1)| &\leq \sum_{\substack{|m|\leq N_1\\ |j|\leq m}}| A(n,l,m,j,t_2) A(m,j,0,0,t_1)| \,\nonumber\\
    &\leq \sum_{\substack{|m|\leq N_1\\ |j|\leq N_1}} \frac{C^2(t/2)^{\sup(|n-m|,|l-j|) + \sup(|m|,|j|)}}{\sup(|n-m|,|l-j|)! \sup(|m|,|j|)!} \,\nonumber \\
    &\leq  4 C^2N_1\sum_{m =0}^{N_1}  \frac{(t/2)^n}{(n-m)! m!}\, \nonumber\\
    &\leq 4 C^2 N_12^{N_1}  \frac{(t/2)^n}{n!} \, \nonumber\\
    &\leq 3^{N_1}\frac{(t/2)^n}{n!} \, .
\end{align}
The last inequality holds if $N_1$ is large enough.
We get similar estimates if $n<0$ and if $|l| \geq n$. 

Now, if $0 \leq l \leq n <N_1$, we have that 
\begin{align}
     |A^2(n,l,0,0, \{t_1, t_2\}, N_1)| &\leq \sum_{\substack{|m|\leq N_1\\ |j|\leq m}}| A(n,l,m,j,t_2) A(m,j,0,0,t_1)|\,\nonumber \\
    &\leq \sum_{\substack{|m|\leq N_1\\ |j|\leq N_1}} \frac{C^2(t/2)^{\sup(|n-m|,|l-j|) + \sup(|m|,|j|)}}{\sup(|n-m|,|l-j|)! \sup(|m|,|j|)!}  \, \nonumber\\
    &\leq 3N_1C^2 \left( \sum_{m=-N_1}^{-1} \frac{(t/2)^{n-2m}}{(n-2m)! } + \sum_{m=0}^n \frac{(t/2)^n}{(n-m)! m!} + \sum_{m=n+1}^{N_1} \frac{(t/2)^{2m-n}}{(m-n)! m!} \right)\, \nonumber\\
    &\leq 10N_1 C^2\frac{2^{N_1} (t/2)^n}{n!}\, \nonumber\\
    &\leq \frac{3^{N_1} (t/2)^n}{n!} \, .
\end{align}
The cases $N_1 \geq-n \geq |l|$ and $|l| \leq |n| \leq N_1$ are handled similarly. This proves the claim for $k=2$.

For $k \geq 2$, if we assume that $n \geq |l| \geq N_{k-1}$, we have the following estimate:

\begin{align}
    |A^{k+1}(n,l,0,0, \{t_i\}, \{N_i\})| &\leq \sum_{\substack{m\leq N_k\\ |j|\leq m}}| A(n,l,m,j,t_k) A^{k}(m,j,0,0, \{t_i\}, \{N_i\})|\, \nonumber\\
    &\leq \sum_{\substack{m\leq N_k\\ |j|\leq N_k}} \frac{C3^{N_1+N_2 \ldots +N_{k-1}}(t/2)^{\sup(|n-m|,|l-j|) + \sup(|m|,|j|)}}{\sup(|n-m|,|l-j|)! \sup(|m|,|j|)!}\, \nonumber \\
    &\leq  4C N_{k}3^{N_1+N_2 \ldots +N_{k-1}}\sum_{m \leq N_k}  \frac{(t/2)^n}{(n-m)! m!}\, \nonumber\\
    &\leq 4C N_k3^{N_1+N_2 \ldots +N_{k-1}}2^{N_k}  \frac{(t/2)^n}{n!}\, \nonumber\\
    &\leq 3^{N_1+N_2 \ldots +N_k}\frac{(t/2)^n}{n!}\, .
\end{align}

The cases $-n \geq |l|\geq N_1$ and $|l| \geq |n|\geq N_1$ are handled similarly. 

In the case $|l| \leq n \leq N_k$, we obtain the following estimate:

    \begin{align}
     |A^{k+1}(n,l,0,0, \{t_i\}, \{N_i\})| &\leq \sum_{\substack{m\leq N_k\\ |j|\leq m}}| A(n,l,m,j,t_k) A^k(m,j,0,0,\{t_i\}, \{N_i\})|\, \nonumber\\
    &\leq \sum_{\substack{m\leq N_k\\ |j|\leq N_k}} \frac{C(t/2)^{\sup(|n-m|,|l-j|) + \sup(|m|,|j|)}}{\sup(|n-m|,|l-j|)! \sup(|m|,|j|)!} \, \nonumber\\
    &\leq 3CN_k \left( \sum_{m=-N_k}^{-1} \frac{(t/2)^{n-2m}}{(n-2m)! } + \sum_{m=0}^n \frac{(t/2)^n}{(n-m)! m!} + \sum_{m=n+1}^{N_k} \frac{(t/2)^{2m-n}}{(m-n)! m!} \right)\, \nonumber\\
    &\leq 10N_k\frac{2^{N_k}(t/2)^n}{n!}\, \nonumber\\
    &\leq \frac{3^{N_1+ \ldots + N_k} (t/2)^n}{n!}\, .
\end{align}

The cases $|l| \leq -n \leq N_k$, $|n| \leq l \leq N_k$ and $|n| \leq -l \leq N_k$ are dealt with similarly, which completes the proof of Lemma \ref{lemma:boundsonak}.

\end{proof}
We will now use the bounds obtained in Lemma \ref{lemma:boundsonak} to "push" a single pole $Y_a^b(x-x_0)$ away:

\begin{lemma}\label{lemma:polepushingone}
    There are constants $\epsilon_0$ and $t_0$ such that if $t < t_0$ and $\epsilon < \epsilon_0$, then by choosing $N_k := |\log \epsilon t| C^k$, for any $a=0,1$ and $|b| \leq a$ , sequence $\{t_i\}$ where $|t_i| < t/100$ and any $x$ such that for any $1 \leq j \leq k$, $|x - x_0 - \sum_{i \leq j} t_i| > t/10$

    \begin{align}
        Y_a^b(x-x_0) &= \sum_{\substack{n\leq N_k\\ |l|\leq n}} A^k(n,l,a,b, \{t_i\}, \{N_i\}) Y_n^l(x-x_0-\sum_{i \leq k} t_i) + \sum_{i \leq k} R_i(x) \label{eq:inductiononpoles}\, ,\\
         |A^k(n,l,a,b, \{t_i\}, \{N_i\})| &\leq \frac{3^{N_1 + N_2 \ldots N_{k-1}} \left(\frac{t}{200}\right)^{\sup(|n-1|,|l-1|)!}}{\sup(|n-1|,|l-1|)!}\label{eq:boundsoninductionpoles}\, ,\\
         \sup_{\bigcup\limits_{j \leq k}B_{t/10}(x_0 + \sum_{i \leq j}t_i)}|R_i(x)| &< \frac{\epsilon}{16\cdot  2^i} \, .\label{eq:boundsoninductionpoles2}
    \end{align}
\end{lemma}

\begin{proof}
For $k=1$,  choosing $R_1$ as

\begin{align}
    R_1(x) := \sum_{\substack{n> N_1\\ |l|\leq n}} A(n,l,a,b,t_1)Y_n^l(x-x_0-t_1)\, ,\nonumber
\end{align}
we obtain that if $|x-x_0-t_1| > t/10$, then using the bounds \eqref{eq:boundsonbesselsecondkind} and \eqref{eq:boundsona}  gives us that

\begin{align}
    |R_1(x)| &< \sum_{\substack{n> N_1\\ |l| \leq n}}  |A(n,l,a,b,t_1)Y_n^l(x-x_0-t_1)| \, \nonumber\\
    &\leq \sum_{n > N_1} 3n \frac{\left(\frac{t}{200}\right)^{n-a}C \left(\frac{t}{20}\right)^{-n-1}n!}{(n-a)!}\, \nonumber\\
    &\leq \sum_{n >N_1} C n^2 t^{-2} 10^{-n}\, \nonumber\\
    &\leq \frac{\epsilon}{32}
\end{align}
if $N_1 :=C_1 |\log \epsilon t| $ with $C_1$ large enough.

Hence, if $|x-x_0|>t/10$, 

\begin{align}
    Y_a^b(x-x_0) = \sum_{\substack{n \leq N_1\\ |l| \leq n}} A(n,l,a,b,t_1)Y_n^l(x-x_0-t_1) + R_1(x)
\end{align}

with $|R_1(x)| \leq \epsilon/8$.

We now assume that $$ Y_a^b(x-x_0) = \sum_{\substack{n \leq N_{k-1}\\ |l| \leq n}} A^{k-1}(n,l,a,b, \{t_i\}, \{N_i\}) Y_n^l(x-x_0-\sum_{i \leq k-1}t_i) + \sum_{i \leq k-1} R_i(x)$$ with conditions \eqref{eq:boundsoninductionpoles} and \eqref{eq:boundsoninductionpoles2} satisfied.

Now, if $|x-x_0-\sum_{i \leq k}| > t/10$ we know that

\begin{align}
    Y_a^b(x-x_0) &= \sum_{\substack{n \leq N_k\\ |l| \leq n}} A^{k}(n,l,a,b, \{t_i\}, \{N_i\}) Y_n^l(x-x_0-\sum_{i \leq k} t_i) + R_k(x) + \sum_{i \leq k-1} R_i(x) \, ,\label{eq:polepushedyn}\\
    R_k(x) &:= \sum_{\substack{n > N_k\\ |l| \leq n}} A^{k}(n,l,a,b, \{t_i\}, \{N_i\}) Y_n^l(x-x_0-\sum_{i \leq k} t_i)\, ,
\end{align}

The bounds on $A^k(n,l,a,b, \{t_i\}, \{N_i\})$ hold by Lemma \ref{lemma:boundsonak}. We will now estimate the supremum of $R_k(x)$ if $|x-x_0 - \sum_{i \leq k} t_i| >10t$:

\begin{align}
    |R_k(x)| &\leq \sum_{\substack{n > N_k\\ |l| \leq n}} |A^k(n,l,a,b, \{t_i\}, \{N_i\}) Y_n^l(x-x_0-\sum_{i \leq k} t_i)|\, \nonumber\\
    &\leq \sum_{\substack{n > N_k\\ |l| \leq n}} \frac{\left(\frac{t}{200}\right)^{n-1} 3^{N_1 + N_2 +\ldots + N_{k-1}}Cn! }{\left(\frac{t}{20}\right)^{n+1}(n-1)!}\, \nonumber\\
    &\leq C 3^{N_1 + N_2 +\ldots + N_{k-1}}\sum_{n>N_k, } \frac{3n^2}{10^n t^2} \nonumber\\
    &\leq \frac{3^{N_1 + N_2 +\ldots + N_{k-1}-N_k}}{t^2}\, \nonumber\\
    &\leq \frac{\epsilon}{16 \cdot 2^k} \, .
\end{align}

Therefore, if $|x-x_0 - \sum_{i \leq j} t_i| > t/10$ for any $1 \leq j \leq k$, then $|R_j(x)| <\frac{\epsilon}{4 \cdot 2^j}$ for any $1 \leq j \leq k$ as well.

This completes the proof of Lemma \ref{lemma:polepushingone}.
\end{proof}

We will now estimate the various parameters when pushing all the poles of the expansion \eqref{eq:expansionuepsilon} and complete the proof of Proposition \ref{lemma:approxwithpolesmoved}:

\begin{proof}[Proof of Proposition \ref{lemma:approxwithpolesmoved}]
We know that for each $y_j$, by condition \ref{con:secondomega} on $\Omega'$ there are points $\{y_{i,j}\}$, $i \leq K$ such that $d(\Omega, y_{i,j})> t/10$, $d(y_{i,j}, y_{i+1,j}) < t/100$ and $|y_{K,j}| > 10R$. We now fix $y_{0j} := y_j$ and $t_{ij} := y_{i+1, j}-y_{i,j}$.

We define $N_k'(\epsilon): =  C^k\log \frac{M|\partial \Omega'|}{\ep t} $. For any  $j \leq N_p(\ep)$ and $k \geq 1$, by Lemma \ref{lemma:polepushingone} we have the following:

\begin{align}
     \alpha_a^b(j) Y_a^b(x-y_j) &= \sum_{\substack{n \leq N_k'(\epsilon)\\ |l|\leq n}} A^k(n,l,a,b, \{t_{ij}\},\{N_{j}'(\epsilon)\}) \alpha_a^b(j) Y_n^l(x-y_{K,j})  + \sum_{i\leq k}R_{ijab}(x) \label{eq:onepolepushed}\, ,\\
    \sup_\Omega|R_{ijab}| &< \frac{\epsilon}{16N_p(\epsilon) \, 2^i}\, .
\end{align}
Therefore, we have the following expansion:

\begin{align}  
    u_{\epsilon,2,k}(x)&:= \sum_{j \leq N_p(\epsilon)} \sum_{\substack{n \leq N_k'(\epsilon)\\ |l| \leq n}} \sum_{\substack{a \leq 1\\ |b| \leq a}} A^k(n,l,a,b, \{t_{ij}\},\{N_{j}'\}) \alpha_a^b(j) Y_n^l(x-y_{K,j})\, ,  \\
    u_{\ep,1} - u_{\ep,2,k} &:=\sum_{j \leq N_p(\epsilon)} \sum_{i\leq k} \sum_{\substack{a \leq 1\\ |b| \leq a}}R_{ijab} \, ,
\end{align}
where the $R_{ijab}$ were defined in \eqref{eq:onepolepushed}.

Since for any $j \leq N_p(\ep)$ and $i \leq k$, $\sup_\Omega |R_{ijab}| < \frac{\epsilon}{16N_p(\epsilon) 2^i}$, 

\begin{align}
    \sup_\Omega |u_{\ep,1} - u_{\ep,2,k}| < \epsilon/4 \, .
\end{align}

 Hence, by choosing $u_{\epsilon,2}:=u_{\epsilon,2,K}$, we have the following expansion:

\begin{align}
    u_{\epsilon,2}(x) =& \sum_{j \leq N_p(\epsilon)} \sum_{\substack{n \leq N_K'(\epsilon)\\ |l| \leq n}} \sum_{\substack{a \leq 1\\ |b| \leq a}} A^K(n,l,a,b, \{t_{ij}\},\{N_{j}'\}) \alpha_a^b(j) Y_n^l(x-y_{K,j})  \label{eq:expansionuepsilonsecondkind}\, ,\\
     \sup_\Omega |u_{\epsilon,1}-u_{\epsilon,2}| <& \,  \epsilon/4 \, ,
\end{align}

which completes the proof of Proposition \ref{lemma:approxwithpolesmoved}.
\end{proof}

\section{Step 3: Convert a function with poles outside $B_{10R}$ to a finite sum of Bessel functions of the first kind in $B_R$}

Using formula \eqref{eq:additionsecondfirst} into the expansion \eqref{eq:expansionuepsilonsecondkind}, we obtain the following expansion:

\begin{align}
    u_{\ep,2}(x) =& \sum_{\substack{m\geq 0\\ |q| \leq m}} \beta_K(m,q) J_m^q(x) \label{eq:expansionuepsilonbessel}\, ,\\
    \beta_K(m,q):=& \sum_{j \leq N_p(\epsilon)} \sum_{n \leq N_K'(\epsilon)} \sum_{\substack{a \leq 1\\ |b| \leq a}}B(n,l,m,q,y_{K,j}) A^K(n,l,a,b, \{t_{ij}\},\{N_{i}'\}) \alpha_a^b(j) \label{eq:expansionbetak}\, .
\end{align}

We will find bounds on $\beta_K$:

\begin{lemma}\label{lemma:boundsonbetak}
    If $m \geq N_K'(\ep)+ CR$, then
\begin{align}
    |\beta_K(m,q)| \leq  \frac{CM |\partial \Omega'|}{t \epsilon} 3^{2N_K'(\epsilon)}(2/5R)^m(m+2)!\, .
\end{align}

  If $m \leq N_K'(\ep)+CR$, then we have the weaker  bound:

  \begin{align}
      |\beta_K(m,q)| \leq  \frac{CM |\partial \Omega'|}{t \epsilon} 3^{2N_K'(\epsilon)}2^m(m+2)!\, .
  \end{align}
\end{lemma}

\begin{proof}
If $m > N_K'(\ep)+CR$, by using bounds \eqref{eq:boundsonbn2} and \eqref{eq:boundsonAk} into the expansion \eqref{eq:expansionbetak}, we obtain the following:
    \begin{align}
    |\beta_K(m,q)| &\leq \frac{CM |\partial \Omega'|}{t \epsilon} \left(\sum_{\substack{n \leq N_{K}'(\epsilon)\\ |l| \leq n}}  \frac{3^{2N_{k-1}'(\epsilon)}(t/2)^n}{n!}  (m+n+1)!(1/5R)^{m+n+1}\right)\nonumber\\
 &\leq \frac{CM |\partial \Omega'|}{t \epsilon} 3^{2N_K'(\epsilon)} \left(\sum_{n \leq N_{K}'(\epsilon)} 2^m t^n (m+2)! (1/5R)^{m+n+1}\right)\nonumber \\
 &\leq \frac{CM |\partial \Omega'|}{t \epsilon} 3^{2N_K'(\epsilon)}(2/5R)^m(m+2)!\, .
\end{align}

Finally, if $m \leq N_K'(\ep) +CR$, using the bounds \eqref{eq:boundsonbn1} gives us instead that

\begin{align}
    |\beta_K(m,q)| &\leq \frac{CM |\partial \Omega'|}{t \epsilon} \left(\sum_{\substack{n \leq N_{K}'(\epsilon)\\ |l| \leq n}}  \frac{3^{2N_{K-1}'(\epsilon)}(t/2)^n}{n!}  (m+n+1)!\right)\nonumber\\
 &\leq \frac{CM |\partial \Omega'|}{t \epsilon} 3^{2N_{K-1}'(\epsilon)} \left(\sum_{n \leq N_{K}'(\epsilon)} 2^m t^n (m+2)! \right)\nonumber \\
 &\leq \frac{CM |\partial \Omega'|}{t \epsilon} 3^{2N_K'(\epsilon)}2^m(m+2)!\, .
\end{align}
which completes the proof of Lemma \ref{lemma:boundsonbetak}.

\end{proof}

Hence, if $|x| < R$, for any choice of $N'>2N_K'(\ep)$ the following holds:

\begin{align}
\left| \sum_{\substack{m > N'\\ |q|\leq m}} \beta_K(m,q) J_m^j(x)\right| &\leq \frac{CM |\partial \Omega''|}{t \epsilon}\sum_{\substack{m > N'\\ |q|\leq m}} 3^{2N_K'(\epsilon)}   \frac{(2/5R)^m (m+2)! (R/2)^m}{m!} \nonumber\\
&\leq \frac{C(R)M |\partial \Omega''|}{t \epsilon} (3)^{2N_K'(\epsilon)} 3^{-N'}\label{eq:boundsonRkprime}\, .
\end{align}

We are now ready to complete the proof of Theorem \ref{thm:maintheorem1}:

\begin{proof}
By choosing 

\begin{align}
    N' := C N_K'(\epsilon) \label{eq:defnprime}
\end{align} and defining $u_{\epsilon,3}$ as
\begin{align}
    u_{\epsilon,3}(x) :=     \sum_{\substack{m \leq N'\\ |j| \leq m}}\beta_K(m,j)J_m^j(x)\label{eq:expansionueinfirstorder}\, ,
\end{align},

we have from \eqref{eq:boundsonRkprime} that 

\begin{align}
     \sup_\Omega |u_{\epsilon,3}-u_{\epsilon,2}| <& \,  \epsilon/4 \label{eq:boundsonr3}\, .
\end{align}

Recall that we defined $N_K'(\ep) = C^K \log \frac{M |\partial \Omega'|}{t\epsilon}$. By our construction of $\Omega'$ (see Lemma \ref{lemmaomegaprime}), we know that $|\partial \Omega'| \leq CR^3t^{-1}$. Therefore, 

\begin{align}
    N' \leq C^K \log\frac{R M}{t \epsilon} \label{eq:boundsongamma}\, .
\end{align}

Choosing $u_\ep := u_{\epsilon,3}$ and combining estimates \eqref{eq:boundsuepsilon1}, \eqref{eq:boundsepsilon2} and \eqref{eq:boundsonr3}, 

\begin{align}
\sup_{\Omega} |u - u_{\epsilon}| < 3\epsilon/4\, ,
\end{align}

which completes the proof of Theorem \ref{thm:maintheorem1}.

\end{proof}

\section{Approximation of a finite sum of Bessel functions of the first kind by rescaled toral eigenfunctions}

Using formula \eqref{eq:fouriertransformbessel} into the expansion \eqref{eq:expansionueinfirstorder}, we obtain the following:
\begin{align}
 u_{\epsilon,3}(x) &= \int_{\mathbb S^2} \beta(y)e^{ix \cdot y} dy\, ,\\
\beta(y) &:= \sum_{\substack{m \leq \, N' \\ |j| \leq m}} (4 \pi i^n)^{-1} \beta_k(m,j)H_m^j(y)\, .
\end{align}

We know that $\sup_{S^2} |H_m^j| \leq C \sqrt{m}$ and $\sup_{S^2} |\nabla H_m^j| \leq Cm^{3/2}$. Therefore, by using Lemma \ref{lemma:boundsonbetak}, with our choice \eqref{eq:defnprime} of $N'$ we get the following bounds for $\beta$ and $\nabla \beta$:

\begin{align}
  \sup_{\mathbb S^2}\left( |\beta(y)| + |\nabla \beta(y)|\right) &\leq \sum_{\substack{m \leq N'\\ |j| \leq m}}\frac{CM |\partial \Omega'|}{t \epsilon} 3^{2N_K'(\epsilon)}2^m(m+4)!\nonumber\\
   &\leq \left(\frac{RM}{t\ep}\right)^{C^K \log\log\frac{R M}{t \epsilon}}\, .
\end{align}

Now, if we are given a set of points $\{y_i\}, i \leq I$ on $\mathbb S^2$ such that every for $y \in \mathbb S^2$, there is an $i  \leq I$ such that $d(x,y_i)\leq \eta/2$, then by choosing as $\{V_i\}$ the Voronoi partition of $\mathbb S^2$ associated with $\{y_i\}$ we obtain the following estimate:
\begin{align}
    \sup_{\Omega}\left| u_{\epsilon,3}(x) - \sum_{i \leq I} |V_i|\beta({y_i})e^{ix \cdot y_i}  \right| \leq \eta CR \sup_{\mathbb S^2}\left(|\beta(y)| + |\nabla \beta(y)| \right)\, .
\end{align}

Hence, if $\eta <  \frac{\epsilon}{\left(\frac{RM}{t\ep}\right)^{C^K \log\log\frac{R M}{t \epsilon}}}  $, the following bounds hold:

\begin{align}
    \sup_{\Omega} |u_{\epsilon,3}(x) -  \sum_{i \leq I} |V_i|\beta({y_i})e^{ix \cdot y_i}| \leq \epsilon/4\, .
\end{align}

We will use the following result on the density of rational points on the unit sphere with given height:

\begin{theorem}\label{thm:densityrationalpoints}
    For any $\delta >0$, there is a constant $C_\delta$ such that for any point $y \in \mathbb S^2$ and odd $n$, there is a rational point $y_n:=\left( \frac{a}{n}, \frac{b}{n}, \frac{c}{n}\right)$ such that $|y -y_n| < C(\delta) n^{-1/4 + \delta}$
\end{theorem}

Therefore, for any $\eta>0$ and any $y \in \mathbb S^2$, if  $n \geq C\eta^{-5}$, then there is a $y_n :=\left( \frac{a}{n}, \frac{b}{n}, \frac{c}{n}\right) $ such that $a^2+b^2 +c^2 = n^2 $ and $|y-y_n|\leq \eta$.

We are ready to complete the proof of Theorem \ref{thm:maintheorem2}.

\begin{proof}[Proof of Theorem \ref{thm:maintheorem2}]

Let $N$ be chosen as

\begin{align}
    N := \left(\frac{\epsilon}{\left(\frac{RM}{t\ep}\right)^{C^K \log\log\frac{R M}{t \epsilon}}}  \right)^{-5}\, .
\end{align}

The following upper bound for $N$ holds:

\begin{align}
    N   \leq \left(\frac{RM}{t\ep}\right)^{C^K \log\log\frac{R M}{t \epsilon}}\label{eq:boundonN}\, .
\end{align}

From theorem \ref{thm:densityrationalpoints}, we know that if $n$ is the smallest odd integer such that $n^2 \geq N$ , then there are points $\{ y_i \} \subset \mathbb{S}^2, i \leq I(\epsilon)$ such that for any $y \in \mathbb S^2$, there is a $i \leq I(\epsilon)$ such that $|y-y_i| \leq \frac{\epsilon}{\gamma^{C(R)^k \log\log \lambda}}$. Therefore, the function $ u_{\epsilon,4}(x):=\sum_{i \leq I(\ep)} |V_i|\beta({y_i})e^{ix \cdot y_i}$ satisfies

\begin{align}
    \sup_{\Omega} \left|u_{\epsilon,3}(x) - u_{\epsilon,4}(x)\right| \leq \epsilon/4\, .
\end{align}

Now, the function $u_\mathbb T(x) := u_{\epsilon,4}(n x)$ solves $-\Delta u_\mathbb T = n^2u_\mathbb T $ and is periodic with respect to the lattice $2 \pi \mathbb Z^3$. Let $\psi: \mathbb R^3 \to \mathbb T^3$ be the canonical projection and $\psi^{-1}$ its local inverse around the origin. The Laplacian eigenfunction $\phi_{n^2} := u_{\mathbb T}\circ\psi^{-1}$  satisfies

\begin{align}
    \sup_{\Omega/n} |u(nx) - \phi_{n^2}(\psi(x))| < \epsilon \, .
\end{align}

Furthermore, by the bound \eqref{eq:boundonN}, we have that 
\begin{align}
   n^2 \leq \left( \frac{ MR}{\epsilon t} \right)^{C^K\log\log \frac{ MR}{\epsilon t}}\, ,
\end{align}

which completes the proof of Theorem \ref{thm:maintheorem2}.
\end{proof}
\bibliographystyle{plain} 
\bibliography{ref.bib}

\end{document}